\documentclass[12pt,amscd]{amsart}
\usepackage[all]{xy}
\usepackage{graphicx}
\usepackage{amsmath,amsxtra,amssymb,latexsym, amscd,amsthm}
\usepackage{indentfirst}
\usepackage[mathscr]{eucal}
\usepackage[T1]{fontenc}
\usepackage[left]{lineno}

\newtheorem{thm}{Theorem}[section]
\newtheorem{thm*}{Theorem}[]

\newtheorem{lem}[thm]{Lemma}
\newtheorem{prop}[thm]{Proposition}
\theoremstyle{definition}

\newtheorem{exm}[thm]{Example}

\newcommand{\NN}{\mathbb N}
\newcommand{\ZZ}{\mathbb Z}
\newcommand{\QQ}{\mathbb Q}
\newcommand{\m}{\mathfrak m}
\newcommand{\eps}{\varepsilon}
\newcommand{\sat}{\mathrm{sat}}
\DeclareMathOperator{\depth}{depth}

\DeclareMathOperator{\reg}{reg}

\DeclareMathOperator{\pd}{pd}

\DeclareMathOperator{\Inc}{Inc}
\DeclareMathOperator{\Sym}{Sym}
\DeclareMathOperator{\Hilb}{Hilb}
\DeclareMathOperator{\HF}{HF}
\DeclareMathOperator{\HP}{HP}
\DeclareMathOperator{\End}{end}
\DeclareMathOperator{\ini}{in}
\DeclareMathOperator{\im}{im}
\DeclareMathOperator{\coker}{coker}
\DeclareMathOperator{\ord}{ord}

\begin{document}
\title[Postulation and homological invariants of invariant chains] {Postulation and homological invariants of invariant chains}

\author[N.T. Hang]{Nguyen Thu Hang}
\address{Thai Nguyen University of Sciences, Phan Dinh Phung Ward, Thai Nguyen, Vietnam}
\email{hangnt@tnus.edu.vn}

\author{Tran Nam Trung}
\address{Institute for Artificial Intelligence, VNU University of Engineering and Technology, Hanoi, Vietnam}
\email{tntrung@vnu.edu.vn}

\date{}

\dedicatory{}
\commby{}
\begin{abstract} Let $(I_n)$ be a nonzero proper homogeneous $\Inc$-invariant chain in\break  $R_n=K[x_1,\ldots,x_n]$. We prove that
$p(R_n/I_n)=\rho n+\beta$  for $n$  large enough, and $\reg I_n=\rho n+O(1)$, where $p$ denotes the postulation number and
$\rho$ is a nonnegative integer. We also express $\rho$ in terms of the
exponents of any compatible initial chain. In any field has characteristic two, we construct two symmetric contraction chains using finite local algebras and evaluation maps. The first has projective dimension $n-1$ for even $n$ and $n-2$ for odd $n$; the second has regularity $10$ for even $n$ and $11$ for odd $n$. These formulas hold for all sufficiently large $n$ and disprove the general eventual-linearity conjectures for homogeneous invariant chains.
\end{abstract}

\maketitle
\section{Introduction}
Let $R_n=K[x_1,\ldots,x_n]$ with the standard grading over a field $K$, and set $R=\bigcup_{n\ge1}R_n$. We study chains of homogeneous ideals $I_n\subseteq R_n$ preserved by increasing maps of the variable indices. Such chains are called $\Inc$-invariant. Chains preserved by all finite permutations are called $\Sym$-invariant (symmetric for short). Every symmetric chain is $\Inc$-invariant. We work with one row of variables, none of which is fixed by the action.

Every invariant chain stabilizes: for large $n$, the ideal $I_n$ is
generated by relabelings of a fixed member of the chain. This finiteness
theory began with Cohen~\cite{Cohen67,Cohen87} and was developed by
Aschenbrenner--Hillar~\cite{AH}, Hillar--Sullivant~\cite{HS}, and
Kahle--Le--R\"omer~\cite{KLR}. Nagel and R\"omer~\cite{NR} introduced the corresponding theory of FI- and OI-modules. These results lead to a
numerical question: how do homological invariants change as the number
of variables grows?

Le, Nagel, Nguyen, and R\"omer conjectured that projective dimension and\break Castelnuovo--Mumford regularity are eventually linear (see 
\cite[Conjecture~1.3]{LNNRpd}, \cite[Conjecture~1.1]{LNNR}).
A sequence is \emph{eventually linear} if it equals $an+b$ for all
sufficiently large integers $n$. Murai~\cite{Murai} proved both statements for symmetric monomial chains. Raicu~\cite{Raicu} independently proved the regularity statement, and Murai--Raicu~\cite{MR} described the equivariant Betti spaces. For $\Inc$-invariant monomial chains, Le and Nguyen~\cite[Theorems~1.2 and~4.2]{LN} proved eventual linearity of projective dimension for contraction chains and existence of an integral limit for normalized regularity.

For edge ideals, Hoang--Nguyen--Tran~\cite{HNT} proved that regularity is
eventually constant, with value $2$ or $3$. Hoa, Hoang, Le, Nguyen, and
Nguyen~\cite{HHHLNN} determined the eventual depths of the quotients and hence their projective dimensions. Hoang--Koley--Le~\cite{HKL} studied further asymptotic properties of the associated graph chains. 

In this paper, we consider general homogeneous chains. We begin with the postulation number $p(M)$, the last degree in which
the Hilbert function of a graded module $M$ differs from its Hilbert
polynomial. For powers of ideals, Trung~\cite{Trung2009} proved eventual
linearity of the regularity index of the Hilbert function of $I^qM$
over a Noetherian standard graded algebra over an Artinian ring.
Here the parameter is the number of variables. We use the rationality
of equivariant Hilbert series~\cite{NRHilb,Nagel}, together with
Nagel's description of the denominator in one row, to prove the following.

A chain is \emph{nonzero and proper} if $0\ne I_n\ne R_n$ for all
sufficiently large $n$.
\begin{thm}[Theorems~\ref{thm:postulation} and~\ref{prop:postulationslope}]\label{thm:intro-growth}
Let $(I_n)$ be a nonzero proper homogeneous $\Inc$- or $\Sym$-invariant
chain. There are integers $\rho\ge0$ and $\beta$ such that
\begin{align*}
 p(R_n/I_n)&=\rho n+\beta\text{ for all }n\gg0,  \\
   \reg I_n&=\rho n+O(1).
\end{align*}
In particular,
$$ \lim_{n\to\infty}\frac{p(R_n/I_n)}n
 =\lim_{n\to\infty}\frac{\reg I_n}n=\rho.$$
For any initial chain $\mathcal J$ defined by an $\Inc$-compatible monomial
order, one has $\rho=w(\mathcal J)-1$, where $w(\mathcal J)$ is the stable minimum of the largest exponents of its minimal generators.
\end{thm}

The proof does not require a contraction assumption. Partial fractions
in the equivariant Hilbert series give the postulation formula.
Counting standard monomials with bounded exponents determines $\rho$;
the regularity estimate then follows from the monomial bound of
Le--Nagel--Nguyen--R\"omer.

The leading term of projective dimension is already known:
$\pd I_n=n+O(1)$ by \cite[Proposition~4.3]{LNNRpd}. We include a short proof
in Proposition~\ref{thm:pdlimit}. The bounded errors in these formulas need
not become constant, even for symmetric contraction chains.

\begin{thm}\label{thm:intro-pd}
Suppose $\operatorname{char}K=2$. There is a homogeneous symmetric ideal
$J\subset R$ whose contractions $J_n=J\cap R_n$ satisfy, for every $n\ge4$,
$$ \pd J_n=
 \begin{cases}
 n-1,&n\text{ even},\\
 n-2,&n\text{ odd}.
 \end{cases}$$
The quotient $R_n/J_n$ has dimension one, with depth zero for even $n$
and depth one for odd $n$.
\end{thm}

A second construction gives periodic regularity.
\begin{thm}\label{thm:intro-reg}
Suppose $\operatorname{char}K=2$. There is a homogeneous symmetric ideal
$I\subset R$ whose contractions $I_n=I\cap R_n$ satisfy, for every $n\ge7$,
$$ \reg I_n=
 \begin{cases}
 10,&n\text{ even},\\
 11,&n\text{ odd}.
 \end{cases}$$
The quotient $R_n/I_n$ has dimension one.
\end{thm}

Theorems~\ref{thm:intro-pd} and~\ref{thm:intro-reg} disprove the general
eventual-linearity conjectures for homogeneous invariant chains. The
projective-dimension conjecture is stated for the quotients, and
$\pd(R_n/J_n)=\pd J_n+1$ gives the same conclusion. The examples are
nonmonomial and do not settle the corresponding monomial conjectures or
the characteristic-zero case.

The paper is organized as follows. Section~\ref{Pre} introduces the notation and the common evaluation construction. In Section~\ref{sec:postulation}, Theorems~\ref{thm:postulation} and~\ref{prop:postulationslope} prove Theorem~\ref{thm:intro-growth}, we also record the asymptotic projective dimension. Sections~\ref{sec:pd} and~\ref{sec:regularity} establish the counterexamples in Theorems~\ref{thm:intro-pd} and~\ref{thm:intro-reg}.

\section{Preliminaries}
\label{Pre}
Write $[n]=\{1,\ldots,n\}$ and $\m_n=(x_1,\ldots,x_n)\subset R_n$.
The field $K$ is arbitrary unless otherwise stated.

\subsection{Invariant chains}
Let $\Inc$ be the monoid of strictly increasing maps $\pi:\NN\to\NN$,
acting by $\pi(x_j)=x_{\pi(j)}$, and put
\[
 \Inc_{m,n}=\{\pi\in\Inc:\pi(m)\le n\}.
\]
A chain $(I_n)$ is $\Inc$-invariant if
$\pi(I_m)\subseteq I_n$ for $m\le n$ and $\pi\in\Inc_{m,n}$.
Let $\Sym$ be the group of finite permutations of $\NN$, and let
$\Sym(n)$ be the subgroup fixing every index greater than $n$.
A chain is $\Sym$-invariant if $\sigma(I_m)\subseteq I_n$ for $m\le n$
and $\sigma\in\Sym(n)$. Every injection $[m]\hookrightarrow[n]$ extends
to an element of $\Sym(n)$, so every symmetric chain is $\Inc$-invariant.

A \emph{contraction chain} satisfies $I_n=I\cap R_n$, where
$I=\bigcup_n I_n$. Such chains are also called saturated in the
invariant-chain literature. We use $L^\sat$ only for saturation with
respect to the graded maximal ideal.

Every invariant chain stabilizes: for some $r$,
\begin{equation}\label{eq:chainstability}
 I_n=\langle\pi(I_r):\pi\in\Inc_{r,n}\rangle_{R_n}, \text{ for all } n\ge r.
\end{equation}
A monomial order $\prec$ on $R$ is $\Inc$-compatible if $u\prec v$
implies $\pi(u)\prec\pi(v)$ for every $\pi\in\Inc$.
For an $\Inc$-compatible monomial order, the initial ideals
$J_n=\ini(I_n)$ form an invariant monomial chain, and
\begin{equation}\label{eq:initialcomparison}
 \Hilb(R_n/I_n;t)=\Hilb(R_n/J_n;t),\quad
 \reg(R_n/I_n)\le\reg(R_n/J_n),
\end{equation}
(see \cite{HS,KLR,NR}). The quotients $R_n/I_n$ form a cyclic module over
the polynomial OI-algebra $(R_n)$, and over its FI analogue when the chain
is symmetric. Here OI has finite ordered sets and order-preserving
injections; FI has finite sets and all injections.

\subsection{Postulation and homological invariants}
Let $S=K[y_1,\ldots,y_s]$ be standard graded and let $M$ be a nonzero
finitely generated graded $S$-module. Write
$$ \HF_M(q)=\dim_K M_q,\quad
 \Hilb(M;t)=\sum_{q\in\ZZ}\HF_M(q)t^q.$$
Its Hilbert polynomial is denoted by $\HP_M$. We define
\begin{equation}\label{eq:postdefinition}
 p(M)=\max\{q\in\ZZ:\HF_M(q)\ne\HP_M(q)\}.
\end{equation}
All integer degrees are included. Thus $p(S)=-s$ for $s\ge1$, and the
first degree of permanent agreement is $p(M)+1$. For a nonzero rational
function $f=P/Q$, set $\deg_\infty f=\deg P-\deg Q$.

Let $\m=(y_1,\ldots,y_s)$ and
$\End E=\sup\{q:E_q\ne0\}$, with $\End0=-\infty$.
We use the local cohomology formulas
\begin{equation}\label{eq:localinvariants}
 \depth M=\min\{i:H^i_\m(M)\ne0\},\quad
 \reg M=\max_i\{\End H^i_\m(M)+i\}.
\end{equation}
The Auslander--Buchsbaum formula gives $\pd M+\depth M=s$.
For a nonzero proper homogeneous ideal $L\subset S$,
\begin{equation}\label{eq:idealquotient}
 \reg L=\reg(S/L)+1,\quad
 \pd L=\pd(S/L)-1.
\end{equation}
Also $L^\sat=L:\m^\infty$ and $H^0_\m(S/L)=L^\sat/L$.
We refer to \cite{BH,Eisenbud} for these facts.

\begin{lem}\label{lem:postdegree}
For every nonzero finitely generated graded $S$-module $M$,
\[
 p(M)=\deg_\infty\Hilb(M;t)\le\reg M.
\]
\end{lem}
\begin{proof}
After shifting the grading, we may write
$\Hilb(M;t)=h(t)/(1-t)^d$, where $d=\dim M$ and
$h(t)=\sum_{j=0}^r h_jt^j$ with $h_r\ne0$.
If $d=0$, then $p(M)=r=\reg M$. If $d>0$, then
$$ \HP_M(q)=\sum_{j=0}^r h_j\binom{q-j+d-1}{d-1},$$
with binomial coefficients evaluated as polynomials, whereas $\HF_M(q)$
is the sum over $j\le q$. For $q>r-d$, every omitted term vanishes.
At $q=r-d$, the only nonzero omitted term is
$h_r\binom{-1}{d-1}=(-1)^{d-1}h_r$. Thus $p(M)=r-d$.
In a minimal free resolution over $S$, every shift $j$ in homological
degree $i$ satisfies $j\le\reg M+i\le\reg M+s$. Hence the Hilbert
numerator with denominator $(1-t)^s$ has degree at most $\reg M+s$,
which gives $p(M)\le\reg M$. Both conclusions are preserved by grading shifts.
\end{proof}

\begin{lem}\label{lem:boundeddimension}
For a nonzero proper homogeneous $\Inc$-invariant chain, there is an
integer $r$ such that
$$ \dim R_n/I_n\le r-1, \text{ for all } n\ge r.$$
\end{lem}
\begin{proof}
Choose a compatible initial chain $(J_n)$ and a nonconstant monomial
$u\in J_r$. A coordinate prime containing $J_n$ cannot omit $r$ variables:
an increasing map from $[r]$ to those positions would send $u$ to an
element of $J_n$ outside the prime. Minimal primes of monomial ideals
are coordinate primes, so $\dim R_n/J_n\le r-1$.
Initial ideals preserve dimension.
\end{proof}

\subsection{The evaluation construction}\label{subsec:charts}
Let $\mathcal A=(A_S)$ be a family of finite-dimensional commutative local
$K$-algebras with residue field $K$, indexed by finite sets.
Each $A_S$ has distinguished nilpotent elements $u_i$, for $i\in S$.
Assume that injections of label sets induce compatible injective
homomorphisms carrying each $u_i$ to its relabeling. For $S\ne\varnothing$, assume that the $u_i$ generate $A_S$ as a $K$-algebra. Give $T$ degree one and $A_S$ degree zero. Define homogeneous maps
\begin{align*}
 e_{n,i} : R_n&\longrightarrow A_{[n]\setminus\{i\}}[T,T^{-1}]\\
  x_i&\mapsto T, \    x_j\mapsto Tu_j \text{ for } j\ne i,\\
e_{n,*}:R_n&\longrightarrow A_{[n]}[T,T^{-1}]\\
 x_j&\mapsto Tu_j,
\end{align*}
and set
\begin{equation}\label{eq:genericideals}
 Q_n(\mathcal A)=\bigcap_{i=1}^n\ker e_{n,i},\quad
 L_n(\mathcal A)=Q_n(\mathcal A)\cap\ker e_{n,*}.
\end{equation}
In degree $d\ge0$, omit the common factor $T^d$ and write
$$ \Phi^{\mathcal A}_{n,d}:(R_n)_d\longrightarrow
 V_n(\mathcal A)=\bigoplus_{i=1}^n A_{[n]\setminus\{i\}}$$
for the direct sum of the coordinate evaluations. We use the same
convention for $e_{n,*}$.

\begin{lem}\label{lem:charts}
The ideals $L_n(\mathcal A)$ form a symmetric contraction chain.
For $n\ge2$, the quotient $B_n=R_n/L_n(\mathcal A)$ has dimension one,
$L_n(\mathcal A)^\sat=Q_n(\mathcal A)$, and 
\begin{equation}\label{eq:chartcohomology}
 \begin{aligned}
 H^1_{\m_n}(B_n)_d&\cong\coker\Phi^{\mathcal A}_{n,d},\\
 H^0_{\m_n}(B_n)_d&\cong
 e_{n,*}(\ker\Phi^{\mathcal A}_{n,d}), \text{ for all } \ d\ge 0.
 \end{aligned}
 \end{equation}
\end{lem}
\begin{proof}
For $s\ge n$, the old evaluations extend along the injective algebra
maps, and every new axis restricts to $e_{n,*}$. Thus
$L_s(\mathcal A)\cap R_n=L_n(\mathcal A)$. Relabeling the evaluations
gives symmetry.

The kernel of $e_{n,i}$ has radical $(x_j:j\ne i)$ and is saturated:
if $\m_n^qf\subseteq\ker e_{n,i}$, then $T^qe_{n,i}(f)=0$, so $e_{n,i}(f)=0$. Thus $Q_n(\mathcal A)$ is saturated
and its quotient has dimension one. Nilpotence of $(u_1,\ldots,u_n)$
implies that $e_{n,*}$ vanishes in all large degrees. Consequently
$Q_n(\mathcal A)/L_n(\mathcal A)$ has finite length, and
$L_n(\mathcal A)^\sat=Q_n(\mathcal A)$.

After localization at $x_i$, the kernels of the other evaluations
become the unit ideal, since they contain a power of $x_i$.
The map induced by $e_{n,i}$ is surjective: $x_i$ maps to $T$, and
the ratios $x_j/x_i$ map to the generators of the local algebra. Therefore
\[
 (B_n)_{x_i}\cong A_{[n]\setminus\{i\}}[T,T^{-1}].
\]
All localizations at two distinct variables vanish. The \v{C}ech complex
reduces to $B_n\longrightarrow\bigoplus_i(B_n)_{x_i}$.
Its cokernel in degree $d$ is $\coker\Phi^{\mathcal A}_{n,d}$; its
kernel is $Q_{n,d}(\mathcal A)/L_{n,d}(\mathcal A)$, identified with the
stated image under $e_{n,*}$.
\end{proof}
\section{Postulation and asymptotic growth}\label{sec:postulation}

Set $R_0=K$ and $I_0=0$. For $e\ge0$, put
$h_e(t)=1+t+\cdots+t^e$ and
$\lambda_*(t)=(1-t)^{-1}$. For a graded OI- or FI-module $M$, write
$H_n(t)=\Hilb(M_n;t)$. Nagel's one-row denominator theorem
\cite[Corollary~5.13]{Nagel} gives
\begin{equation}\label{eq:nageldenominator}
 \sum_{n\ge0}H_n(t)s^n
 =\frac{g(s,t)}{(1-t)^A(1-t-s)^k
       \prod_{j=1}^b(1-sh_{e_j}(t))}
\end{equation}
for a finitely generated graded OI- or FI-module over the one-row
polynomial algebra, generated in nonnegative degrees. Here
$g\in\ZZ[s,t]$ and $A,k,b,e_j$ are nonnegative integers. A grading
shift allows negative degrees. These Hilbert series have integer coefficients, so we work over $\QQ$
even when $K$ has positive characteristic.

\begin{lem}\label{lem:partialfractions}
Suppose \eqref{eq:nageldenominator} holds. For all sufficiently large $n$,
\begin{equation}\label{eq:branches}
 H_n(t)=P_*(n,t)\lambda_*(t)^n+
       \sum_{e\in E}P_e(n,t)h_e(t)^n,
 \qquad P_*,P_e\in\QQ(t)[n],
\end{equation}
where $E$ is a finite set of nonnegative integers. If the pole orders of $H_n$ at $t=1$ are bounded,
then $P_*=0$. If $e_0$ is the largest index with $P_{e_0}\ne0$, then
$\deg_\infty H_n=e_0n+\beta$ for an integer $\beta$ and all large $n$.
\end{lem}
\begin{proof}
Partial fractions in $s$ over $\QQ(t)$ give \eqref{eq:branches}, since
$[s^n](1-s\lambda)^{-a}=\binom{n+a-1}{a-1}\lambda^n$. A polynomial
part affects only finitely many indices. For nonzero
$P(n,t)\in\QQ(t)[n]$, both $\deg_\infty P(n,t)$ and
$\ord_{t=1}P(n,t)$ are eventually constant. Indeed, after clearing a
denominator independent of $n$, the relevant coefficient is a nonzero
polynomial in $n$ and has only finitely many integer zeros.

A nonzero $P_*(n,t)(1-t)^{-n}$ has pole order $n+O(1)$ at $1$,
whereas the other terms have bounded pole orders. Thus bounded pole
orders force $P_*=0$. The remaining terms have degrees $en+O(1)$ with distinct values of $e$;
the $P_*$ term, if present, has degree $-n+O(1)$.
For large $n$, the term of highest degree is therefore unique.
\end{proof}

\begin{thm}\label{thm:postulation}
Let $(I_n)$ be a nonzero proper homogeneous invariant chain. There are
integers $\rho\ge0$ and $\beta$ such that
\[
 p(R_n/I_n)=\rho n+\beta\text{ for all } n\gg 0.
\]
\end{thm}
\begin{proof}
Apply \eqref{eq:nageldenominator} to the cyclic OI-module with components
$R_n/I_n$. Lemma~\ref{lem:boundeddimension} bounds the pole orders at
$t=1$, so $P_*=0$. Since the quotients are nonzero, at least one $P_e$ is nonzero.
Lemmas~\ref{lem:postdegree} and \ref{lem:partialfractions} give the
formula for $p(R_n/I_n)$ with $\rho=e_0\ge0$.
\end{proof}

For a nonconstant monomial $u$, let $w(u)$ be its largest exponent.
For a nonzero proper monomial ideal $J$, let $G(J)$ denote its minimal
monomial generating set and put $w(J)=\min\{w(u):u\in G(J)\}$.
If an invariant monomial chain
$\mathcal J=(J_n)$ stabilizes at $r$, then $w(J_n)=w(J_r)$ for $n\ge r$.
Indeed, divisibility by relabeled generators of $J_r$ gives
$w(J_n)\ge w(J_r)$, while $J_r\subseteq J_n$ gives the reverse inequality. Write $w(\mathcal J)$ for
this stable value. The one-row bound of
\cite[equation~(4), with $i=0$]{LNNR} gives
\begin{equation}\label{eq:monomialbound}
 \reg J_n\le (w(\mathcal J)-1)n+C\text{ for } n\gg 0.
\end{equation}

\begin{thm}\label{prop:postulationslope}
Let $(I_n)$ be a nonzero proper homogeneous invariant chain, and let
$\mathcal J=(J_n)$ with $J_n=\ini(I_n)$ for an $\Inc$-compatible monomial
order. Put $w=w(\mathcal J)$. Then the slope in Theorem~\ref{thm:postulation}
is $w-1$, and
\[
 \reg I_n=(w-1)n+O(1).
\]
In particular, $w(\mathcal J)$ does not depend on the chosen compatible
monomial order.
\end{thm}
\begin{proof}
Let $e_0$ be the largest index with $P_{e_0}\ne0$ in \eqref{eq:branches} for
$H_n(t)=\Hilb(R_n/J_n;t)$. Every monomial with exponents at most
$w-1$ is standard modulo $J_n$. Hence
\begin{equation}\label{eq:box}
 H_n(t)\ge h_{w-1}(t)^n\text{ for } 0<t<1.
\end{equation}
Choose $t_0\in(0,1)$ away from the poles of the coefficient functions.
Equation~\eqref{eq:branches} gives
$H_n(t_0)=O(n^M h_{e_0}(t_0)^n)$ for some $M$.
Since $h_e(t_0)$ strictly increases with $e$, \eqref{eq:box} implies
$e_0\ge w-1$. Conversely, Lemma~\ref{lem:postdegree}, the
initial-ideal comparison, and \eqref{eq:monomialbound} give
\[
 e_0n+\beta
 \le\reg(R_n/I_n)
 \le\reg(R_n/J_n)
 \le(w-1)n+C'.
\]
Thus $e_0=w-1$, and the same inequalities give the regularity formula.
Since $\lim_n\reg I_n/n$ does not depend on the monomial order, neither
does $w(\mathcal J)$. Together with Theorem~\ref{thm:postulation}, this
proves Theorem~\ref{thm:intro-growth}.
\end{proof}

\begin{exm}\label{ex:CI}
For $d\ge1$, let $I_n=(x_1^d,\ldots,x_n^d)$. Then
$\Hilb(R_n/I_n;t)=h_{d-1}(t)^n$ and
$p(R_n/I_n)=(d-1)n$. Thus every nonnegative integer occurs as a slope.
For the symmetric chain $I_n=(x_j^d-x_1^d:2\le j\le n)$, the quotient
is a one-dimensional complete intersection. For $n\ge2$,
\[
 p(R_n/I_n)=(n-1)(d-1)-1,\qquad
 \reg I_n=(n-1)(d-1)+1.
\]
\end{exm}

The leading term of projective dimension is already known
\cite[Proposition~4.3]{LNNRpd}. For completeness, we give a proof using the dimension bound above.

\begin{prop}\label{thm:pdlimit}
For a nonzero proper invariant chain, there is an integer $r$ such that
$$ n-r\le\pd I_n\le n-1\text{ for all } n\ge r.$$
In particular, $\lim_{n\to \infty }(\pd I_n)/n= 1$.
\end{prop}
\begin{proof}
Lemma~\ref{lem:boundeddimension} gives
$0\le\depth(R_n/I_n)\le r-1$ for large $n$.
Auslander--Buchsbaum and \eqref{eq:idealquotient} yield
\[
 \pd I_n=n-1-\depth(R_n/I_n),
\]
which proves the assertions.
\end{proof}

Thus, eventual linearity of projective dimension is equivalent to
eventual constancy of quotient depth. The next section shows that
this constancy can fail.

\section{A symmetric chain with periodic depth}\label{sec:pd}

Throughout this section, $\operatorname{char}K=2$.
We construct the chain in Theorem~\ref{thm:intro-pd} and compute its
finite-length submodule.

\subsection{The local algebras}
For a finite set $S$, define
\begin{equation}\label{pd:C}
 D_S=K[z,u_i:i\in S]/
 (z^3,\ u_i^2+zu_i+z+z^2,\ z^2(u_i+u_j)(u_k+u_l)),
\end{equation}
where the last relations use four distinct labels. Write $D_m=D_{[m]}$ and
\[
 E_m=K[u_1,\ldots,u_m]/
 (u_i^2,\ (u_i+u_j)(u_k+u_l)),
 \qquad i,j,k,l\text{ are distinct}.
\]
For $S\subseteq[m]$, write $u_S=\prod_{i\in S}u_i$.

\begin{lem}\label{pd:lem:algebras}
For $m\ge3$, the graded dimensions of $E_m$ are
\begin{equation}\label{pd:A-dim}
 \dim(E_m)_0=1,\  \dim(E_m)_1=m,\ 
 \dim(E_m)_2=m,\  \dim(E_m)_3=1,\ 
 \  (E_m)_{\ge4}=0.
\end{equation}
Let $e_1,\ldots,e_m$ be the standard basis of $K^m$. The assignment
\begin{equation}\label{pd:edge}
 u_i u_j\longmapsto(e_i+e_j,1)\in K^m\oplus K
\end{equation}
identifies $(E_m)_2$ with its image. For a quadratic, the first coordinates
are its vertex incidences, and the last coordinate, the sum of its
coefficients, is its trace. All squarefree cubic monomials have
the same nonzero class $\vartheta$. The class
\[
 \Omega=u_1u_2+u_1u_3+u_2u_3
\]
is independent of the chosen triple, and
$u_i\Omega=\vartheta$, $u_i\vartheta=0$ for every $i$.
Moreover,
\begin{equation}\label{pd:C-basis}
 D_m=K\{u_S:S\subseteq[m]\}\oplus
 zK\{u_S:S\subseteq[m]\}\oplus z^2E_m
\end{equation}
as vector spaces. Injections of label sets induce injective homomorphisms
between the algebras $D_S$.
\end{lem}
\begin{proof}
The vectors in \eqref{pd:edge} span an $m$-dimensional space. Their first
coordinates span the hyperplane of coordinate sum zero, while a triangle
has image $(0,1)$. The kernel is spanned by four-cycle relations.
Indeed, eliminate edges not incident to a fixed vertex by adding triangles
through that vertex. Zero vertex incidences then force the remaining
edge vector to vanish. A combination of triangles has trace zero precisely
when the sum of its coefficients is zero. It is therefore a combination
of differences of triangles. Such differences are generated by differences
of triangles sharing an edge, which are four-cycle relations.

Multiplying the four-cycle relations by suitable variables identifies
triples sharing two labels. Hence all squarefree cubics have the same
class $\vartheta$. This class
is nonzero: the functional assigning one to every squarefree cubic
annihilates all cubic relations. Multiplication by a suitable edge kills
every squarefree quartic. This proves \eqref{pd:A-dim}.
Each triangle has image $(0,1)$ in \eqref{pd:edge}, proving that $\Omega$
is independent of its labels. The multiplication formulas follow.

Before the four-cycle relations are imposed, the monic quadratics in
\eqref{pd:C} give the basis $z^hu_S$, where $0\le h\le2$.
The added relations lie in the $z^2$ summand, where the quadratic
relations become $u_i^2=0$. The resulting quotient of that summand is
therefore $z^2E_m$.
Thus \eqref{pd:C-basis} holds. Formula \eqref{pd:edge} and the nonzero
cubic class show that $E_m\to E_{m+1}$ is injective for $m\ge3$;
the smaller cases follow from their squarefree bases. The same is then
true for $D_m\to D_{m+1}$, and permutations give arbitrary injections.
\end{proof}

The defining relations give
\begin{equation}\label{pd:powers}
 u_i^2=z+zu_i+z^2,\quad u_i^3=zu_i+z^2,\quad
 u_i^4=z^2,\quad u_i^5=z^2u_i,\quad u_i^6=0.
\end{equation}
In particular, $z=u_i^2+u_i^3$. Thus each $D_S$ is finite and local
with residue field $K$, and the $u_i$ generate it when $S\ne\varnothing$.
The family $\mathcal D=(D_S)$ therefore satisfies Lemma~\ref{lem:charts}.

\subsection{The chain and its finite-length part}
Using \eqref{eq:genericideals}, set
$$ Q_n=Q_n(\mathcal D),\quad J_n=L_n(\mathcal D),$$
and denote $e_{n,*}$ by $\xi_n$.
By Lemma~\ref{lem:charts}, $(J_n)$ is a symmetric contraction chain,
$J_n^\sat=Q_n$, and $\dim R_n/J_n=1$ for $n\ge2$.
Put
$$ T_n=(x_i^2x_j^2:i<j).$$
We have
\begin{equation}\label{pd:sandwich}
 Q_n\subseteq T_n.
\end{equation}
Consider a monomial of a homogeneous $f\in Q_n$
with at most one exponent at least two. Evaluate at that coordinate axis,
or at any axis if the monomial is squarefree. In the $z^0$ summand, its image is squarefree and cannot coincide with
the image of another monomial of the same degree: the missing exponent
is determined by homogeneity. Its coefficient in $f$ must therefore vanish.

By Lemma~\ref{lem:charts},
\begin{equation}\label{pd:image}
 H^0_{\m_n}(R_n/J_n)=Q_n/J_n\cong\xi_n(Q_n).
\end{equation}
In each homogeneous degree, we omit the common power of $T$ from
the evaluations.

\begin{prop}\label{pd:main}
For $n\ge4$,
\begin{equation}\label{pd:torsion}
 H^0_{\m_n}(R_n/J_n)\cong
 \begin{cases}
 R_n/(x_2-x_1,\ldots,x_n-x_1,x_1^2)(-6),&n\text{ even},\\
 0,&n\text{ odd}.
 \end{cases}
\end{equation}
\end{prop}
\begin{proof}
We determine $\xi_n(Q_n)$ in each degree.

\paragraph{Degrees below six}
The ideal $T_n$ has no monomials of degree below four.
If $$f=\sum_{i<j}a_{ij}x_i^2x_j^2\in Q_{n,4},$$ the coefficient of $zu_j$
at axis $i$ is $a_{ij}$, so $f=0$.
In degree five, write
\[
 f=\sum_{i\ne j}b_{ij}x_i^3x_j^2+
 \sum_{\{i,j\},k}c_{ij;k}x_i^2x_j^2x_k.
\]
The second sum uses distinct indices, with $\{i,j\}$ unordered.
Set coefficients with repeated indices equal to zero.
The $z$ layer at axis $v$ gives
$$ \sum_j b_{vj}=0,\quad
 b_{vj}+b_{jv}+\sum_k c_{vk;j}=0,\quad
 c_{vj;k}=c_{vk;j}.$$
The three coefficients on each unordered triple are therefore equal;
write their value as $c_{ijk}$ and put
$d_v=\sum_{\{i,j\}\subseteq[n]\setminus\{v\}}c_{ijv}$.
Unindexed sums over $c_{ijk}$ run over unordered triples $i<j<k$.
Summing the middle relation over $j$ gives $\sum_i b_{iv}=0$.
The constant coefficient in the $z^2$ layer at axis $v$ then gives
$d_v=0$. Its cubic coefficient is $\sum c_{ijk}+d_v$, so
$\sum c_{ijk}=0$.

The relations \eqref{pd:powers} give
$$ \xi_n(x_i^3x_j^2)=z^2(u_i+u_iu_j),\quad
 \xi_n(x_i^2x_j^2x_k)
 =z^2(u_k+u_iu_k+u_ju_k+\vartheta).$$
Summing the three terms on each triple therefore gives
\[
 \xi_n(f)=z^2\left[
 \sum_v\left(\sum_jb_{vj}+d_v\right)u_v+
 \sum_{i<j}(b_{ij}+b_{ji})u_iu_j+
 \left(\sum c_{ijk}\right)\vartheta\right].
\]
The linear and cubic parts vanish. The quadratic part has zero vertex
incidences, since both the row and column sums of $(b_{ij})$ vanish,
and zero trace, since $\sum_{i\ne j}b_{ij}=0$.
It is zero by \eqref{pd:edge}. Thus $\xi_n(Q_{n,5})=0$.

\paragraph{Degree six}
Write $f\in Q_{n,6}$ as
\begin{align*}
 f={}&\sum_{i\ne j}d_{ij}x_i^4x_j^2+
 \sum_{i<j}a_{ij}x_i^3x_j^3+
 \sum_{i,j,k}b_{ijk}x_i^3x_j^2x_k\\
 &+\sum_{\{i,j\};\{k,l\}}c_{ij;kl}x_i^2x_j^2x_kx_l+
 \sum_{i<j<k}e_{ijk}x_i^2x_j^2x_k^2.
\end{align*}
All indices in each monomial are distinct. In the $c$ sum, the squared
pair is distinguished from the other pair, and both pairs are unordered.
Extend $a$ and $e$ symmetrically and set coefficients with repeated
indices equal to zero. Put
$$ a_v=\sum_{j\ne v}a_{vj},\quad
 S_v=\sum_{j,k}b_{vjk},\qquad M_v=\sum_{i,k}b_{ivk},\quad
 L_v=\sum_{i,j}b_{ijv}.$$
Let $C_2(v)$ and $C_1(v)$ be the sums of the $c$ coefficients in which
$v$ belongs to the squared pair and the other pair, respectively, and
let $E_v=\sum_{i<j}e_{ijv}$.
The coefficients of $z$, $zu_j$, $zu_ju_k$, and $zu_ju_ku_l$ at axis $v$
give
\begin{align}
 &\sum_jd_{vj}=0,\quad d_{vj}+a_{vj}+\sum_kb_{vkj}=0,\label{pd:z1}\\
 &b_{vjk}+b_{vkj}+b_{jvk}+b_{kvj}+\sum_lc_{vl;jk}=0,\label{pd:z2}\\
 &c_{vj;kl}+c_{vk;jl}+c_{vl;jk}=0.\label{pd:z3}
\end{align}
Summing the second relation in \eqref{pd:z1} over $j$ gives $S_v=a_v$,
and summing over $v$ gives $\sum b_{ijk}=0$.
Summing \eqref{pd:z3} over triples outside $v$ gives $C_2(v)=0$.
Summing \eqref{pd:z2} over unordered pairs outside $v$ gives $S_v=M_v$.
Thus
\begin{equation}\label{pd:sums}
 S_v=a_v,\quad \sum b_{ijk}=0,\qquad C_2(v)=0,\quad S_v=M_v.
\end{equation}
Since $u_i^2\in(z)$ and $u_i^4=z^2$, the terms with coefficients
$d_{ij}$ and $e_{ijk}$ have zero image. For the remaining terms, use
$u_i^3=zu_i+z^2$ and $u_i^2=z(1+u_i)+z^2$.
In the terms with coefficient $c_{ij;kl}$, the two cubic contributions
cancel because they both represent $\vartheta$, and the quartic contribution
vanishes in $E_n$. Thus
\[
 \xi_n(f)=z^2\left(
 \sum a_{ij}u_iu_j+\sum b_{ijk}u_iu_k
 +\sum c_{ij;kl}u_ku_l+\Bigl(\sum b_{ijk}\Bigr)\vartheta\right),
\]
where the sums have the same index ranges as in $f$.
The cubic term vanishes by \eqref{pd:sums}.
The sum of the quadratic coefficients incident to $v$ is
$a_v+S_v+L_v+C_1(v)=L_v+C_1(v)$.
The coefficient of $z^2\vartheta$ at axis $v$ is
$\sum_{v\notin\{i,j,k\}}b_{ijk}+C_1(v)$.
By \eqref{pd:sums}, this equals $L_v+C_1(v)$, hence is zero.
Formula \eqref{pd:edge} now gives $\xi_n(f)=cz^2\Omega$, where
\[
 c=\sum a_{ij}+\sum c_{ij;kl}.
\]
At axis $v$, the quadratic trace and the constant term in the $z^2$
summand give
$$ 0=c+a_v+C_1(v)+E_v,\quad
 0=\sum_i d_{iv}+a_v+E_v.$$
Therefore $\sum_i d_{iv}=c+C_1(v)$. Summing over $v$ and using
$\sum_jd_{vj}=0$ and $\sum_vC_1(v)=0$, we obtain
\begin{equation}\label{pd:parity}
 nc=0.
\end{equation}
Hence $\xi_n(Q_{n,6})=0$ for odd $n$, and
$\xi_n(Q_{n,6})\subseteq Kz^2\Omega$ for even $n$.

\paragraph{Nonvanishing for even $n$}
For $y=(p,q,r,t)$, define
\begin{align*}
 B(p,q,r,t)={}&\sum_{i<j}y_i^3y_j^3+
 \sum_{i<j<k}y_i^2y_j^2y_k^2+tpqr(pq+pr+qr)\\
 &+pqr(p^2r+q^2p+r^2q)\\
 &+t\big[pq^2(p^2+t^2+tq)+qr^2(q^2+t^2+tr)
                +rp^2(r^2+t^2+tp)\big].
\end{align*}
Let $U$ be the sum of the first two sums and write $B=U+V$.
We verify the axis evaluations using only \eqref{pd:powers}, before
imposing the four-cycle relations. At $t=1$, the pair-cube sum is
$z(p+q+r)+z^2(1+pq+pr+qr)$, while the triple-square sum is
$z^2(1+pq+pr+qr)$. Hence $U=z(p+q+r)$.
The two terms of $V$ outside the bracket reduce to
$z^2(p+q+r+pq+pr+qr)$; its bracketed sum reduces to the same expression
plus $z(p+q+r)$. Their $z^2$ terms cancel, so $V=U$.

Since $U$ is symmetric, its value at $p=1$ is $z(q+r+t)$.
At this axis, the two terms of $V$ outside the bracket reduce to
\[
 z\bigl(t(q+r)+q\bigr)+z^2(q+qr+t+qrt).
\]
The last summand of $V$, including its factor $t$, reduces to
$z\bigl(t(1+q)+r(1+t)\bigr)+z^2(q+qr+t+qrt)$.
Again the $z^2$ terms cancel, and the coefficient of $z$ is
$t(q+r)+q+t(1+q)+r(1+t)=q+r+t$.
Thus $B$ vanishes at $t=1$ and $p=1$; cyclic symmetry in $p,q,r$
gives the other two axes.

Evaluating all four variables at distinct distinguished elements gives
\[
 B=z^2(pq+pr+qr+pqr+pqt+prt+qrt+pqrt)
   =z^2(1+t)(pq+pr+qr+pqr).
\]
The factor multiplying $z^2$ has class $(1+t)(\Omega+\vartheta)=\Omega$
in $E_m$, since $t\Omega=\vartheta$ and $t\vartheta=0$. The evaluation
is therefore $z^2\Omega$.
For even $n\ge4$, set
\[
 W_n=\sum_{j=4}^n B(x_1,x_2,x_3,x_j).
\]
Every summand vanishes at the first three axes. At axis $j\ge4$, one
summand vanishes and the other $n-4$ summands have image $z^2\Omega$.
Thus $W_n\in Q_n$, while
$\xi_n(W_n)=(n-3)z^2\Omega=z^2\Omega\ne0$.

\paragraph{Degree seven and higher}
In degree seven, every nonzero image of a monomial of $T_n$ is a multiple
of $z^2\vartheta$. Define
\[
 \delta(u_i)=1+u_i,\qquad\delta(z)=z.
\]
This derivation preserves the relations in \eqref{pd:C}.
For $D=\sum_i\partial/\partial x_i$ and a homogeneous polynomial $f$ of
degree $d$, the Euler identity gives, in every axis chart,
\[
 (Df)_{\mathrm{chart}}=d f_{\mathrm{chart}}+
 \delta(f_{\mathrm{chart}}).
\]
Thus $D(Q_n)\subseteq Q_n$. The same identity holds for $\xi_n$.
Since $\delta(z^2\vartheta)=z^2(\Omega+\vartheta)$, an image
$\lambda z^2\vartheta$ in degree seven gives $\lambda z^2\Omega$ for
$Df$ in degree six. The degree-seven image is therefore zero for odd
$n$. For even $n$, it is the nonzero line generated by
$\xi_n(x_iW_n)=z^2\vartheta$.

Finally, if $\sum_i\lfloor a_i/2\rfloor\ge3$, then $\xi_n(x^a)=0$.
Every remaining monomial of $T_n$ has exactly two exponents at least two,
both at most three. In degree at least eight, each term of its $z^2$
image has squarefree degree at least four and vanishes in $E_n$.
Thus $\xi_n(Q_{n,d})=0$ for $d\ge8$.
Multiplication by each $x_i$ sends $z^2\Omega$ to $z^2\vartheta$ and
kills $z^2\vartheta$. This proves \eqref{pd:torsion}.
\end{proof}

\begin{proof}[Proof of Theorem~\ref{thm:intro-pd}]
For even $n$, Proposition~\ref{pd:main} gives depth zero.
For odd $n$, the quotient has positive depth and dimension one, hence
depth one. Auslander--Buchsbaum gives
\[
 \pd J_n=n-1-\depth(R_n/J_n),
\]
which proves the stated formulas. The alternating values of $\pd J_n-n$
exclude eventual linearity.
\end{proof}
\section{A symmetric chain with periodic regularity}\label{sec:regularity}
Throughout this section, $\operatorname{char}K=2$.
We construct the chain in Theorem~\ref{thm:intro-reg} from a second
family of local algebras. We first use their normal form and moment
formulas to prove that a corrected evaluation map is surjective in
degree nine. Comparing it with the original evaluation map then gives
the local cohomology needed to compute regularity.

\subsection{Local algebras and moment formulas}\label{subsec:reglocal}
For a finite set $S$, define
\begin{equation}\label{reg:eq:local}
 C_S=K[z,u_i:i\in S]/
 \bigl(z^3,\ u_i^2+z+z^2u_i,
 (u_i+u_j)(u_k+u_l)(u_r+u_s)\bigr),
\end{equation}
where the last relations use six distinct labels. Write $C_m$ for $S=[m]$.
Put $\mathcal C=(C_S)$ and set
\begin{equation}\label{reg:eq:ideals}
 I_n=L_n(\mathcal C),\qquad B_n=R_n/I_n.
\end{equation}

To describe $C_m$ for $m\ge5$, set $\theta=u_1$ and
$v_i=u_i+u_1$ for $2\le i\le m$. Write $P=K[z]/(z^3)$ and $A=z^2$.
For four distinct tail labels $i,j,k,l$, define
\begin{equation}\label{reg:eq:wt}
 \omega_i=v_i(v_jv_k+v_jv_l+v_kv_l),\qquad
 \tau=v_iv_jv_kv_l+A(\omega_i+\omega_j+\omega_k+\omega_l).
\end{equation}

\begin{lem}\label{reg:lem:normal}
Let $m\ge5$. The element $\omega_i$ is independent of $j,k,l$, and $\tau$ is independent
of all four labels in \eqref{reg:eq:wt}.
The algebra $C_m$ is free over $P$, with basis
\begin{equation}\label{reg:eq:basis}
 \{1,\theta\}\cdot
 \{1,\ v_i,\ v_iv_j\ (i<j),\ \omega_i,\ \tau\},
\end{equation}
where all indices range over $\{2,\ldots,m\}$.
Its dimension over $K$ is $3(m^2+m+2)$. Multiplication is determined by
\begin{align}
 \theta^2&=z+A\theta,&v_i^2&=Av_i,
 &v_iv_jv_k&=\omega_i+\omega_j+\omega_k,\label{reg:eq:mult1}\\
 v_i\omega_i&=A\omega_i,&
 v_i\omega_j&=\tau+A(\omega_i+\omega_j)\quad(i\ne j),
 &v_i\tau&=0.\label{reg:eq:mult2}
\end{align}
The cubic formula in \eqref{reg:eq:mult1} uses pairwise distinct indices.
All injections of label sets induce injective maps between the algebras $C_S$.
\end{lem}
\begin{proof}
After the change of variables, the cubic relations involving label $1$
become
\[
 v_i(v_j+v_k)(v_l+v_r)=0
\]
for five distinct tail labels. Each relation on six tail labels is the sum
of two such relations. Consider the linear map on squarefree triples
\[
 \psi(v_iv_jv_k)=e_i+e_j+e_k.
\]
Every cubic relation belongs to $\ker\psi$. We prove that these relations
span the kernel. With four tail labels there are no relations, and the
matrix of $\psi$ is $1+J_4$, where $J_4$ is the all-ones matrix.
Its square is the identity in characteristic two. Thus the classes
$\omega_i$ form a basis, and $\psi(\omega_i)=e_i$.

Suppose this description holds on a tail set $U$, with $|U|\ge4$, and add
a new label $p$. For distinct $i,j,k,l\in U$, the relation
$v_i(v_p+v_l)(v_j+v_k)=0$ gives
\[
 [v_iv_jv_p]+[v_iv_kv_p]
 =[v_iv_jv_l]+[v_iv_kv_l]=\omega_j+\omega_k.
\]
Hence the classes
$[v_iv_jv_p]+\omega_i+\omega_j$ agree for pairs sharing a label.
Any two pairs can be joined by a sequence of pairs sharing a label.
The displayed classes therefore have a common value, denoted by $\omega_p$. Every triple involving $p$ is then the sum of its three $\omega$-classes.
These classes are independent because their images under $\psi$ are the
basis vectors $e_i$, including $e_p$. This proves the
kernel assertion by induction. It also shows that the definition of
$\omega_i$ is independent of the auxiliary labels and gives
$v_iv_jv_k=\omega_i+\omega_j+\omega_k$. The definition gives $v_i\omega_i=A\omega_i$. Multiplying the triple identity by $v_i$ then gives
\[
 v_i\omega_j+v_i\omega_k=A(\omega_j+\omega_k).
\]
Expanding \eqref{reg:eq:wt} on four labels gives $v_i\omega_j=v_j\omega_i$.
It follows that $v_i\omega_j+A(\omega_i+\omega_j)$ is independent of
$j\ne i$, and symmetry makes it independent of the pair $(i,j)$.
Expanding on four labels identifies this common value with $\tau$ in
\eqref{reg:eq:wt}. This proves \eqref{reg:eq:mult2}, since
\[
 v_i\tau=v_i\bigl(v_i\omega_j+A(\omega_i+\omega_j)\bigr)
 =A^2\omega_i=0.
\]
A product of four distinct $v$'s is $\tau+A\sum\omega_i$.
A product of five distinct $v$'s vanishes: multiplication of that expression
has four copies of $A\tau$ and terms divisible by $A^2$.
Consequently \eqref{reg:eq:basis} spans.

For independence, let $F$ be the free $P$-module with basis
$\{1,v_j,v_jv_k,\omega_j,\tau\}$, and define $P$-linear operators $X_i$
by the multiplication rules above. We verify their relations on this
basis. On $1$ and the $v_k$, the identities $X_i^2=AX_i$ and
$X_iX_j=X_jX_i$ follow from the symmetry of the formulas for products
of two or three $v$'s.
For a quadratic basis vector, the only new products have four factors.
The defining action of the operators gives
$X_i(\omega_i+\omega_j+\omega_k)=A(\omega_i+\omega_j+\omega_k)$ for
distinct $i,j,k$, which deals with one repeated label. For four distinct
labels, it gives
\[
 X_i(\omega_j+\omega_k+\omega_l)
 =\tau+A(\omega_i+\omega_j+\omega_k+\omega_l),
\]
which is symmetric in all four labels. If one label occurs three times, or two labels each occur twice, both
compositions contain a factor $A^2=0$. These identities prove both operator relations on all
quadratic basis vectors.

On the span of the $\omega_k$ and $\tau$, the relation $X_i^2=AX_i$
follows from $X_i\tau=0$ and $A^2=0$.
For $i\ne j$, applying $X_iX_j$ to $\omega_k$ gives $A\tau$ when
$k\in\{i,j\}$; otherwise the two $A\tau$ contributions cancel.
This is symmetric in $i,j$, and both compositions kill $\tau$.
Thus the $X_i$ commute on $F$.

Each defining cubic kills $1$, since each $\omega_j$ occurs an even
number of times in its expansion. Commutativity then shows that it
kills the cyclic submodule generated by $1$, which is all of $F$ by
\eqref{reg:eq:wt}. Adjoining the commuting operator $\theta$ with
$\theta^2=z+A\theta$ gives a representation of $C_m$ on $F\oplus\theta F$.
Evaluation at $1$ is inverse to the spanning map, so
\eqref{reg:eq:basis} is a basis.

When adding labels, keep the distinguished index fixed. For $m\ge5$,
existing basis vectors remain basis vectors. For $m\le5$, no cubic
relations occur, so the monic quadratics give a free squarefree basis
over $P$; at $m=5$, its change to \eqref{reg:eq:basis} is invertible.
Thus inclusions, and hence all injections, induce injective maps.
\end{proof}

The defining quadratics give
\begin{equation}\label{reg:eq:powers}
 u_i^2=z+z^2u_i,\quad u_i^3=zu_i,\quad u_i^4=z^2,
 \quad u_i^5=z^2u_i,\quad u_i^6=0,\quad z=u_i^2+u_i^5.
\end{equation}
Assign weights $2,1,1,2,3,4$ to $z,\theta,v_i,v_iv_j,\omega_i,\tau$,
respectively, and use the sum of the weights for basis products. The multiplication rules show
that multiplication by $u_i$ increases weight by at least one.
The unique basis vector of weight nine is $\alpha_m=z^2\theta\tau$.
Consequently
\begin{equation}\label{reg:eq:nil}
 (u_1,\ldots,u_m)^{10}=0,\quad
 (u_1,\ldots,u_m)^9=K\alpha_m,\quad
 \alpha_m=z^2\theta\tau\ne0 \text{ for  }m\ge 5.
\end{equation}
For $m<5$, the same nilpotence bound follows from the injection into $C_5$.
The basis gives $\alpha_m\ne0$, and
$\alpha_m=\theta^5v_iv_jv_kv_l$ shows that it belongs to $(u_1,\ldots,u_m)^9$.
For every $S\subseteq[m]$ with $|S|=5$,
\begin{equation}\label{reg:eq:topproducts}
 z^2u_S=\alpha_m,\qquad u_S=\prod_{i\in S}u_i.
\end{equation}
Indeed, expand in $\theta,v_i$; all terms with at least two factors $\theta$
vanish after multiplication by $z^2$, and the remaining terms give
$z^2\theta\tau$. Thus $\alpha_m$ is invariant under permutations and is
preserved by injections.

The normal form gives the following moment formulas for linear functionals
on $C_m$. We shall use them in the interpolation argument.
\begin{lem}\label{reg:lem:moments}
Let $m\ge5$ and $\lambda\in C_m^\vee$. Suppose
\begin{equation}\label{reg:eq:low}
 \lambda(z^hp)=0,\text{ where } 0\le h\le2
\end{equation}
for every polynomial $p$ of total $u$-degree at most three.
Put
\[
 q_h=\lambda(z^h\tau),\quad r_h=\lambda(z^h\theta\tau),\quad
 b_{1h}=q_h,\quad b_{jh}=\lambda(z^h\theta\omega_j)\text{ for } j\ne1.
\]
Use zero for subscripts $h\ge3$. For $0\le h\le2$ and subsets $S\subseteq[m]$ of the indicated size,
\begin{align}
 \lambda(z^hu_S)&=q_h+\sum_{j\in S}b_{jh}& \text{ when } |S|=4,\label{reg:eq:moment4}\\
 \lambda(z^hu_S)&=r_h&\text{ when }|S|=5,\label{reg:eq:moment5}\\
 \lambda(z^hu_S)&=q_{h+1}+r_{h+2}&\text{ when } |S|=6,\label{reg:eq:moment6}\\
 \lambda(z^hu_S)&=r_{h+1}& \text{ when } |S|=7.\label{reg:eq:moment7}
\end{align}
These data determine $\lambda$. If the values on four-element sets in a fixed layer $h$ are all equal to $c$, then $q_h=b_{jh}=c$ for every $j$.
\end{lem}
\begin{proof}
Under \eqref{reg:eq:low}, the only possibly nonzero basis values are
$$ \lambda(z^h\tau),\quad \lambda(z^h\theta\omega_j),\quad
 \lambda(z^h\theta\tau).$$
Expand $u_j=\theta+v_j$ for $j\ne1$. Use
$$ \theta^2=z+A\theta,\quad \theta^3=z\theta,\quad \theta^4=z^2,
 \quad \theta^5=z^2\theta,\quad \theta^6=0. $$
Modulo the subspace annihilated in \eqref{reg:eq:low}, a product of four
variables is $\tau+\theta\sum_{j\in S}\omega_j$ if $1\notin S$, and
$\theta\sum_{j\in S\setminus\{1\}}\omega_j$ if $1\in S$.
Applying $\lambda$ gives \eqref{reg:eq:moment4}.
Products of five, six, and seven variables reduce in the same quotient to
\[
 \theta\tau,\quad z\tau+z^2\theta\tau,\quad z\theta\tau,
\]
whether or not $1\in S$. For a tail set $T$ of size $r$, the elementary symmetric polynomials satisfy
$$ e_3(v_T)=\binom{r-1}{2}\sum_{j\in T}\omega_j,\quad
 e_4(v_T)=\binom r4\tau+A\binom{r-1}{3}\sum_{j\in T}\omega_j,$$
and $e_k(v_T)=0$ for $k\ge5$. Terms with at most two $v$'s are in the subspace from \eqref{reg:eq:low}. This proves \eqref{reg:eq:moment5}--\eqref{reg:eq:moment7}.

Finally, compare two four-element sets differing in one label. If their values
are constant, all $b_{jh}$ are equal; $m\ge5$ ensures that the comparison is possible for any two labels. Equation \eqref{reg:eq:moment4} gives $q_h=c$, and $b_{1h}=q_h$ gives the last assertion.
\end{proof}

\subsection{Evaluation maps and interpolation}
By the normal form and \eqref{reg:eq:powers}, the family $\mathcal C$
satisfies the hypotheses of Lemma~\ref{lem:charts}. Thus the ideals in
\eqref{reg:eq:ideals} form a symmetric contraction chain, and
$\dim B_n=1$ for $n\ge2$.
For the rest of this section, assume $n\ge7$.
Write $\eta_n=e_{n,*}$ and put
\[
 V_n=\bigoplus_{i=1}^n C_{[n]\setminus\{i\}},\quad
 \Phi_{n,d}:(R_n)_d\longrightarrow V_n.
\]
For $d\ge0$, Lemma~\ref{lem:charts} gives
\begin{equation}\label{reg:eq:cohom}
 H^1_{\m_n}(B_n)_d\cong\coker\Phi_{n,d},\qquad
 H^0_{\m_n}(B_n)_d\cong\eta_n(\ker\Phi_{n,d}).
\end{equation}
Equation~\eqref{reg:eq:nil} gives $H^0_{\m_n}(B_n)_d=0$ for all $d\ge10$.

For $f\in(R_n)_9$, define $\eps_n(f)$ by
$\eta_n(f)=\eps_n(f)\alpha_n$, with the factor $T^9$ omitted. Set
\begin{equation}\label{reg:eq:corrected}
 a_n=(\alpha_{[n]\setminus\{i\}})_i\in V_n,\quad
 \widehat\Phi_n(f)=\Phi_{n,9}(f)+\eps_n(f)a_n.
\end{equation}
For a monomial supported on $S$, the two terms in
\eqref{reg:eq:corrected} agree at every axis outside $S$.
Thus its corrected evaluation is supported on $S$.

We use this support property and Lemma~\ref{reg:lem:moments} to prove
the following interpolation result.
\begin{thm}\label{reg:thm:interp}
For every $n\ge7$, $\widehat\Phi_n:(R_n)_9\to V_n$ is surjective.
\end{thm}
\begin{proof}
Suppose $\lambda=(\lambda_i)_i\in V_n^\vee$ annihilates
$\im\widehat\Phi_n$. We show that $\lambda=0$.
For $S\subseteq[n]\setminus\{i\}$ write
$$ A_i(S)=\lambda_i(u_S),\quad
 B_i(S)=\lambda_i(zu_S),\quad
 D_i(S)=\lambda_i(z^2u_S),\quad t_i=\lambda_i(\alpha).$$
For every degree-nine monomial $f$ supported on $T$, we have
\begin{equation}\label{reg:eq:rootrelation}
 \sum_{i\in T}\lambda_i(f|_{x_i=1,\,x_j=u_j})
 +\eps_n(f)\sum_{i\in T}t_i=0.
\end{equation}
All labels in each monomial displayed below are distinct.

\medskip\noindent\textbf{Step 1: vanishing in local degrees at most three.}
Let $g$ be a monomial of degree $d\le3$ not involving $x_i$.
Since $u_i^6=0$, the only nonzero evaluation of $x_i^{9-d}g$ is at axis $i$. Thus $\lambda_i$ vanishes on all
polynomials of $u$-degree at most three. In particular, \eqref{reg:eq:powers} gives
\[
 B_i(\{j\})=0,\qquad
 B_i(\varnothing)+D_i(\{j\})=0,\qquad
 D_i(\{j,k\})=0.
\]
We next apply \eqref{reg:eq:rootrelation} to five monomials whose images
under $\eta_n$ vanish: by \eqref{reg:eq:powers}, each image has a factor
$z^3$. For $x_i^5x_j^2x_k^2$, only the evaluation at axis $i$ is nonzero,
and it equals $z^2$. Hence $D_i(\varnothing)=0$.
The monomial $x_i^5x_j^4$ then gives
$D_i(\varnothing)+D_j(\{i\})=0$, so $D_j(\{i\})=0$ and therefore
$B_j(\varnothing)=0$.

For $x_i^5x_j^3x_k$, the evaluations at axes $i$ and $j$ give
$B_i(\{j,k\})+D_j(\{i,k\})=0$; the remaining evaluation vanishes
because it contains $z^3$. Since the $D$-term is already zero,
$B_i(\{j,k\})=0$. Similarly, $x_i^4x_j^3x_kx_l$ gives
$B_i(\{j,k,l\})+D_j(\{k,l\})=0$, so $B_i(\{j,k,l\})=0$.
Finally, $x_i^3x_j^3x_k^2x_l$ gives
\[
 D_i(\{j,l\})+D_j(\{i,l\})+D_k(\{i,j,l\})=0.
\]
The first two terms vanish, hence so does the third. Relabeling yields
$D_i(S)=0$ for every $|S|\le3$, and likewise $B_i(S)=0$ for $|S|\le3$.
Monomials of $u$-degree at most three with repeated labels are reduced
by \eqref{reg:eq:powers} to these squarefree cases, also after
multiplication by $z$ or $z^2$. Thus every $\lambda_i$ satisfies
\eqref{reg:eq:low}.

\medskip\noindent\textbf{Step 2: vanishing on four-element sets in the $z^2$ layer.}
Apply \eqref{reg:eq:rootrelation} to $x_i^4x_j^2x_kx_lx_r$.
By Step 1, all terms except $D_i(\{j,k,l,r\})$ vanish. Hence
\begin{equation}\label{reg:eq:D4}
 D_i(S)=0\quad(|S|=4).
\end{equation}
Lemma~\ref{reg:lem:moments} implies that the only possibly nonzero basis value in
this layer is $t_i$; in particular $D_i(S)=t_i$ for $|S|=5$.

\medskip\noindent\textbf{Step 3: equality of the top-degree values.}
For a five-element set $T$ and $i\in T$, apply
\eqref{reg:eq:rootrelation} to $x_i^5x_{T\setminus\{i\}}$.
Its image under $\eta_n$ is $\alpha$, and the evaluations at the other
axes vanish under $\lambda$ by \eqref{reg:eq:D4}. Hence
\begin{equation}\label{reg:eq:A4}
 A_i(T\setminus\{i\})=\sum_{j\in T}t_j.
\end{equation}
For a six-element set $T$ and $i\in T$, the monomial
$x_i^4x_{T\setminus\{i\}}$ similarly gives
\begin{equation}\label{reg:eq:A5}
 A_i(T\setminus\{i\})=\sum_{j\in T}t_j.
\end{equation}
For fixed $i$, the left side of \eqref{reg:eq:A5} is independent of the
five-element set by \eqref{reg:eq:moment5}. For $j\ne k$, the assumption $n\ge7$ allows us to choose $i\notin\{j,k\}$
and a four-element set $U$ disjoint from $\{i,j,k\}$. Compare $T=U\cup\{i,j\}$ with
$T'=U\cup\{i,k\}$ to obtain $t_j=t_k$. Denote the common value by $t$.
Consequently the $A_i$-values on four-element sets are $t$, and the values on five-element sets are zero.

\medskip\noindent\textbf{Step 4: vanishing of $t$.}
For distinct $i,j$ in a five-element set $T$, the monomial
$x_i^3x_j^3x_{T\setminus\{i,j\}}$ has image $\alpha$ under $\eta_n$.
Equation~\eqref{reg:eq:rootrelation} therefore gives
\begin{equation}\label{reg:eq:Bpair}
 B_i(T\setminus\{i\})+B_j(T\setminus\{j\})=t.
\end{equation}
Add the three equations for pairs among any three labels of $T$.
The left side is zero and the right side is $3t=t$. Thus $t=0$.
By Lemma~\ref{reg:lem:moments}, all basis values in the $z^0$ and $z^2$ layers
are now zero. Only $\lambda_i(z\tau)$, $\lambda_i(z\theta\omega_j)$,
and $\lambda_i(z\theta\tau)$ may remain.

\medskip\noindent\textbf{Step 5: reduce the remaining layer to one scalar.}
Write $s_j=B_j(S)$ for any five-element set $S$ avoiding $j$; this is well defined
by \eqref{reg:eq:moment5}. For a six-element set $T$ containing $i,j$, apply
\eqref{reg:eq:rootrelation} to $x_i^3x_j^2x_{T\setminus\{i,j\}}$.
The $z^2$ terms and correction terms vanish, leaving
\begin{equation}\label{reg:eq:B4}
 B_i(T\setminus\{i,j\})=s_j.
\end{equation}
Given $j\ne k$, choose an axis $i$ and a four-element set $S$ disjoint
from $\{i,j,k\}$. Apply \eqref{reg:eq:B4} to
$T=S\cup\{i,j\}$ and $T'=S\cup\{i,k\}$ to obtain $s_j=s_k$.
Write their common value as $s$. All values on four- and five-element sets in the $z$ layer
therefore equal $s$. Lemma~\ref{reg:lem:moments} gives
\[
 \lambda_i(z\tau)=\lambda_i(z\theta\omega_j)
 =\lambda_i(z\theta\tau)=s.
\]

\medskip\noindent\textbf{Step 6: vanishing of $s$.}
Finally, let $T$ have seven elements and $i\in T$. Apply
\eqref{reg:eq:rootrelation} to $x_i^3x_{T\setminus\{i\}}$.
By \eqref{reg:eq:moment6}, the contribution at axis $i$ is
$\lambda_i(z\tau)+\lambda_i(z^2\theta\tau)=s$.
At every other axis its value is a $B$-value on a six-element set, namely
$\lambda_j(z^2\tau)=0$. The correction terms are zero since all $t_i=0$.
It follows that $s=0$. Every $\lambda_i$ is therefore zero, which proves
surjectivity.
\end{proof}

\subsection{Parity and regularity}\label{subsec:regproof}
For $n\ge7$, Theorem~\ref{reg:thm:interp} shows that the corrected map
$\widehat\Phi_n$ is surjective. To recover the original map $\Phi_{n,9}$,
we construct a
linear functional $L_n$ satisfying $L_n\widehat\Phi_n=\eps_n$.
Together with \eqref{reg:eq:corrected}, this relation will give a
factorization of $\Phi_{n,9}$ through a rank-one perturbation of the identity.

For $m\ge5$, the elements $z^hb$, with $0\le h\le2$ and $b$ in the
$P$-basis \eqref{reg:eq:basis}, form a $K$-basis of $C_m$.
Write $[z^hb]$ for the corresponding $K$-linear coordinate functional,
with $[b]=[z^0b]$. Put
\begin{equation}\label{reg:eq:mu}
 \mu_m=[\theta\tau]+[z\tau]
 +\sum_{i=2}^m[z\theta\omega_i]+[z\theta\tau]+[z^2\theta\tau].
\end{equation}
The functional $\mu_m$ satisfies \eqref{reg:eq:low}. In the notation of
Lemma~\ref{reg:lem:moments}, its values on the remaining basis elements are
\begin{equation}\label{reg:eq:mutable}
 q_0=q_2=0,\qquad q_1=r_0=r_1=r_2=1,\qquad
 b_{jh}=q_h\quad(0\le h\le2).
\end{equation}
The moment formulas now determine $\mu_m(z^hu_S)$ for $|S|\le7$.
For $|S|\le3$, all values vanish by \eqref{reg:eq:low}.
For $|S|=4$, formula~\eqref{reg:eq:moment4} gives $q_h+4q_h=q_h$,
so the only nonzero value is $\mu_m(zu_S)=1$.
For $|S|=5$, formula~\eqref{reg:eq:moment5} gives value one for each
$0\le h\le2$. For $|S|=6$, the value is $q_{h+1}+r_{h+2}=0$:
when $h=0$ the two terms are both one, and otherwise both are zero.
For $|S|=7$, it is $r_{h+1}$, which is one for $h=0,1$ and zero for $h=2$.

For the remaining sizes, put $r=|S\setminus\{1\}|$ and expand $u_S$
in $\theta$ and the $v_i$. For $|S|\ge8$, terms with at most two
$v$'s vanish because $\theta^6=0$, and products of five distinct $v$'s
also vanish.
When $|S|=8$, the terms with three or four $v$'s are combinations of
$z^2\theta\omega_j$ and $z^2\tau$, both killed by $\mu_m$, also after
multiplication by $z$ or $z^2$.
When $|S|=9$, the only term that can survive is
$\binom r4\theta^5\tau$. Here $r=8$ or $9$, and both binomial
coefficients are even, so $u_S=0$.
Larger products vanish by \eqref{reg:eq:nil}.
For later use, the same expansion gives $zu_S=\alpha_m$ when $|S|=7$:
after multiplication by $z$, only the term with four $v$'s remains,
with odd coefficient $\binom64$ or $\binom74$.

Thus all values $\mu_m(z^hu_S)$ depend only on $h$ and $|S|$.
Since the $z^hu_S$ span $C_m$, this proves that $\mu_m$ is independent
of the distinguished index and compatible with injections.
Also $\mu_m(\alpha_m)=1$. We omit the subscript when the label set is clear.

Define
\[
 L_n((c_i)_i)=\sum_i\mu_{[n]\setminus\{i\}}(c_i).
\]
\begin{lem}\label{reg:lem:parity}
For all $n\ge7$ and $f\in(R_n)_9$,
\begin{equation}\label{reg:eq:parity}
 L_n\Phi_{n,9}(f)=(n+1)\eps_n(f),\qquad
 L_n\widehat\Phi_n(f)=\eps_n(f).
\end{equation}
\end{lem}
\begin{proof}
It suffices to consider a monomial $f=x^\gamma$. If any exponent is at least
six, its simultaneous image is zero. Only the corresponding axis could contribute
to the sum, and the residual degree there is at most three, so its $\mu$ value
is zero as well.

Assume now that every positive exponent is at most five.
Let $m_r$ be the number of exponents equal to $r$, for $1\le r\le5$.
Set
\[
 H=m_2+m_3+2m_4+2m_5,\qquad
 O=m_1+m_3+m_5,\qquad k=O+m_2+m_4.
\]
Thus $2H+O=9$ and $k$ is the support size. Let $E_2$ be the set of labels
with exponent two, and let $S_o$ be the set with odd exponent. Equation
\eqref{reg:eq:powers} gives
\begin{equation}\label{reg:eq:heavy}
 u^\gamma=z^H\sum_{J\subseteq E_2}z^{|J|}u_{S_o\cup J}.
\end{equation}
Terms with $H+|J|\ge3$ vanish.
For $H=0$, the monomial is squarefree of degree nine, hence zero by
the expansion above. If $H=1$, then $O=7$ and
$zu_{S_o}=\alpha$. The terms with $|J|=1$ have the form $z^2u_T$
with $|T|=8$ and vanish by the preceding expansion. If $H=2$, its image is
$z^2u_{S_o}=\alpha$ with $|S_o|=5$. For $H\ge3$, every term is zero.
Thus $\eps_n(f)=1$ exactly when $H=1$ or $2$, and
$\mu(u^\gamma)=\eps_n(f)$ in all cases.

An evaluation at an axis in the support deletes the corresponding
positive exponent from $u^\gamma$. We sum its $\mu$-values using
\eqref{reg:eq:heavy} and the values deduced from \eqref{reg:eq:mutable}.
If $H=0$, every deletion leaves a squarefree product of eight variables,
whose $\mu$-value is zero. If $H\ge3$, then $O\le3$.
Deleting an exponent lowers $H$ by at most two and cannot increase $O$.
Every term not already divisible by $z^3$ is therefore either
$z^2u_S$ with $|S|\le3$, or $zu_S$ with $|S|\le3$ together with terms
$z^2u_T$ with $|T|\le4$. All of these have $\mu$-value zero.

Suppose $H=1$. Then $m_2+m_3=1$ and $m_4=m_5=0$.
Deleting an exponent one gives $zu_S$ with $|S|=6$, possibly with an
additional term $z^2u_T$ of size seven; deleting an exponent three gives
a squarefree product of six variables. These values vanish.
Deleting the unique exponent two, when present, leaves a squarefree
product of seven variables, with value one. The sum over the support
is therefore $m_2$ in $K$.

Suppose $H=2$, so $O=5$.
Deleting an exponent one leaves $z^2u_S$ with $|S|=4$, of value zero.
Deleting an exponent two leaves $zu_S$ with $|S|=5$ and terms
$z^2u_T$ with $|T|=6$, of total value one.
Deleting an exponent three leaves $zu_S$ with $|S|=4$ and one term
$z^2u_T$ with $|T|=5$ for each remaining exponent two; its value is
therefore $1+m_2$.
If an exponent four or five occurs, the constraint
$m_2+m_3+2m_4+2m_5=2$ forces all other exponents to be one.
Deleting that exponent leaves a squarefree product of five or four
variables, with value one or zero, respectively.
The sum is consequently
\[
 m_2+m_3(1+m_2)+m_4=m_2+m_4.
\]
The last equality holds in $K$, since the constraint gives
$m_2\equiv m_3\pmod2$, and hence $m_3(1+m_2)=0$.

Since $O$ is odd and $k=O+m_2+m_4$, these cases give
\[
 \sum_{i\in\operatorname{supp}\gamma}
 \mu\!\left(\prod_{j\ne i}u_j^{\gamma_j}\right)=(k+1)\eps_n(f).
\]
Each axis outside the support contributes $\eps_n(f)$, so the total
is $(n+1)\eps_n(f)$.
Finally $L_n(a_n)=n$, so \eqref{reg:eq:corrected} gives the second equality.
\end{proof}

We now use the parity identity to compute the regularity of $B_n$.
The required linear algebra is the following rank-one calculation.
\begin{lem}\label{lem:rankone}
Let $V$ be a vector space over a field of characteristic two.
Let $a\in V\setminus\{0\}$ and $L\in V^\vee$.
If $L(a)=0$, then $1+aL$ is invertible.
If $L(a)=1$, then
\[
 \ker(1+aL)=Ka,\qquad \im(1+aL)=\ker L.
\]
\end{lem}
\begin{proof}
If $L(a)=0$, then $(1+aL)^2=1$.
If $L(a)=1$, the equation $v+aL(v)=0$ is equivalent to $v\in Ka$.
Also $L(v+aL(v))=0$, and $1+aL$ fixes every element of $\ker L$.
\end{proof}

\begin{proof}[Proof of Theorem~\ref{thm:intro-reg}]
By Lemma~\ref{reg:lem:parity} and \eqref{reg:eq:corrected},
\begin{equation}\label{reg:eq:factor}
 \Phi_{n,9}=(1+a_nL_n)\widehat\Phi_n,
 \qquad L_n(a_n)=n\in K.
\end{equation}
Theorem~\ref{reg:thm:interp} shows that the second factor is surjective.
For even $n$, the first factor is invertible.
For odd $n$, its kernel is $Ka_n$ and its image is $\ker L_n$.
If $n$ is even, $\ker\Phi_{n,9}=\ker\widehat\Phi_n$, so
$\eps_n=L_n\widehat\Phi_n$ vanishes on this kernel.
If $n$ is odd, surjectivity gives $f$ with $\widehat\Phi_n(f)=a_n$.
Then $\Phi_{n,9}(f)=0$ and $\eps_n(f)=L_n(a_n)=1$.
Equation~\eqref{reg:eq:cohom} therefore gives
\begin{equation}\label{reg:eq:topcohom}
 \dim H^0_{\m_n}(B_n)_9=\dim H^1_{\m_n}(B_n)_9
 =\begin{cases}0,&n\text{ even},\\1,&n\text{ odd}.\end{cases}
\end{equation}

\paragraph{Vanishing in degrees at least ten}
Let $M_j$ denote the operator on $V_n$ induced by multiplication by $x_j$.
It acts as the identity at axis $j$ and as multiplication by $u_j$
at every other axis. The operator
$M_\ell$ for $\ell=\sum_jx_j$ is invertible, because at each axis it is
multiplication by $1+\sum u_j$.
For even $n$, surjectivity in every degree $d\ge9$ follows by repeated
multiplication by $\ell$.

For odd $n$, let $H=\im\Phi_{n,9}=\ker L_n$. Write $\mu_i$ and
$\alpha_i$ for the functional and socle element in the component at axis $i$.
For $c$ in that component, choose $k\ne i$ and put
\[
 h=\iota_i(c)+\mu_i(c)\iota_k(\alpha_k),
\]
where $\iota_j$ is the inclusion of the $j$th component. Then $h\in H$, and $M_i h=\iota_i(c)$, since $u_i\alpha_k=0$.
Thus $\sum_iM_iH=V_n$, proving surjectivity in degree ten.
Multiplication by $\ell$ again gives surjectivity in every higher degree.
Thus both local cohomology modules vanish in degrees at least ten, by
\eqref{reg:eq:nil} and \eqref{reg:eq:cohom}. Therefore $\reg B_n=10$ for
odd $n$ and $\reg B_n\le9$ for even $n$.

\paragraph{The lower bound for even $n$}
In $C_n$, the subspace of weight at least eight has basis
\[
 z^2\tau,\quad z^2\theta\omega_i,\quad\alpha_n.
\]
Write $\sigma_n=\sum_i u_i=n\theta+\sum_{i=2}^n v_i$.
The multiplication rules give
\[
 \sigma_n(z^2\tau)=n\alpha_n,\quad
 \sigma_n(z^2\theta\omega_i)=(n-2)\alpha_n,\quad
 \sigma_n\alpha_n=0.
\]
Since $\eta_n((R_n)_8)$ lies in the subspace of weight at least eight,
these identities give $\eta_n(\ell f)=0$ for even $n$ and every $f\in(R_n)_8$.
Apply \eqref{reg:eq:parity} to $\ell f$. The nonzero functional $L_nM_\ell$
annihilates $\im\Phi_{n,8}$. Hence $H^1_{\m_n}(B_n)_8\ne0$, and
$\reg B_n=9$. Finally $\reg I_n=\reg B_n+1$, proving
Theorem~\ref{thm:intro-reg}.
\end{proof}

\end{document}